\documentclass[11pt,reqno]{amsart}
\usepackage[T1]{fontenc}
\usepackage{lmodern}
\usepackage[letterpaper,margin=1in,headheight=13pt,headsep=18pt]{geometry}
\usepackage{amssymb}
\usepackage[hidelinks]{hyperref}
\hypersetup{pdftitle={Decidability of the Skolem Problem from Vojta's Conjecture},pdfauthor={Alexey Kravatskiy}}
\pdfmapfile{+lm.map}
\pdfmapfile{+cm.map}
\pdfmapfile{+symbols.map}
\pdfmapfile{+euler.map}
\newtheorem{theorem}{Theorem}
\newtheorem{proposition}{Proposition}[section]
\newtheorem{lemma}[proposition]{Lemma}
\numberwithin{equation}{section}
\makeatletter
\renewcommand{\subsection}{\@startsection{subsection}{2}{\z@}%
  {.6\linespacing\@plus.25\linespacing}{.18\linespacing}%
  {\normalfont\bfseries}}
\makeatother
\title[The Skolem problem from Vojta's conjecture]{Decidability of the Skolem Problem\\from Vojta's Conjecture}
\author{Alexey Kravatskiy}
\address{MIRIAI (Moscow Independent Research Institute of Artificial Intelligence), Moscow, Russia}
\email{\href{mailto:kravatskii.a@miriai.org}{kravatskii.a@miriai.org}}
\date{15 December 2026}

\begin{document}
\begin{abstract}
We prove that the Skolem problem is decidable for rational linear
recurrences. More precisely, we compute the entire zero set as a finite set
and finitely many arithmetic progressions. After a finite prefix, we split
the indices into residue classes. If the recurrence vanishes identically on
a class, that class contributes an arithmetic progression of zeros. On each
remaining class, we use an effective form of Vojta's inequality to compute
how far to search for zeros. We give a short proof of this result and its
Lean adaptation.
\end{abstract}
\maketitle

\section*{Introduction}

Let $r$ be a positive integer. Rational coefficients $c_0,\ldots,c_{r-1}$ and initial values
$u_0,\ldots,u_{r-1}$ determine the sequence
\[
u_{n+r}=c_{r-1}u_{n+r-1}+\cdots+c_0u_n \qquad (n\ge 0).
\]
The Skolem problem asks whether $u_n=0$ for some $n\ge0$. The
Skolem--Mahler--Lech theorem~\cite{skolem,lech} says that the zero set
is the union of a finite set and finitely many arithmetic progressions.
This qualitative statement does not by itself establish decidability:
it gives no stopping bound for the search for zeros outside those
progressions.

After reducing Rudin's conjecture on squares in arithmetic progressions
to $abc$~\cite{rudin}, we investigated whether the Skolem problem could
also be reduced to a Diophantine inequality. From the coefficients and
initial values we compute the progressions and use OpenAI's effective
truncated Vojta theorem~\cite[Theorem A]{vojta} to obtain a cutoff for
the remaining zeros. We prove the following effective form of the
Skolem--Mahler--Lech theorem.

\begin{theorem}[Effective zero set]\label{theorem:1}
From the coefficients and initial values one can compute a finite set
$F\subseteq\mathbb N$ and finitely many integer pairs $(a_j,q_j)$, with
$a_j\ge 0$ and $q_j>0$, such that
\[
\{n\in\mathbb N:u_n=0\}=F\cup\bigcup_j(a_j+q_j\mathbb N),
\qquad \mathbb N=\{0,1,2,\ldots\}.
\]
In particular, the Skolem problem is decidable.
\end{theorem}

Appendix~\ref{app:lean} describes our Lean formalization of this
result~\cite{skolemlean}.

On a nondegenerate residue class, a minimal vanishing sum gives a
point whose height grows linearly with the index, while its truncated
boundary count grows at most logarithmically. Vojta's inequality then
bounds the index outside a computable proper closed subset. Descent
on its lower-dimensional components completes the bound.

Section~\ref{sec:1-minimal-vanishing-sums} reduces the problem to minimal
sums. Section~\ref{sec:2-a-height-bound-on-each-component} gives the cutoff
on a component, and Section~\ref{sec:3-descent-and-termination} handles the
exceptional components by induction on dimension.

\section*{Related work}

Luca, Ouaknine, and Worrell~\cite[Conjecture 4.2 and \S 6]{luca} showed
that their conjecture on gaps between good primes, a strengthening of the
Cramér--Granville conjecture, would imply decidability of the Skolem problem.

See Appendix~\ref{app:comparison} for a detailed comparison of our proof with
the concurrent proofs of Alp\"oge, Anonymous, and Claude and of Goel.

\section{Minimal vanishing sums}\label{sec:1-minimal-vanishing-sums}

\subsection{Reduction to residue classes}\label{sec:11-reduction-to-residue-classes}

\begin{proposition}[Nondegenerate decomposition]\label{proposition:1.1}
One can compute integers $s\ge 0$ and $q>0$, a number field $K$, and, for
each $0\le a<q$, an expression
\begin{equation}\label{eq:sequence}
v_n=u_{s+a+qn}=\sum_{i=1}^{k}P_i(n)\alpha_i^n
\qquad(n\ge 0).
\end{equation}
Here $P_i\in K[x]$ are nonzero, $\alpha_i\in K^\times$, and no quotient
$\alpha_i/\alpha_j$ with $i\ne j$ is a root of unity. The terms may depend
on $a$, and the sum may be empty.
\end{proposition}

\begin{proof}
Let $M$ be the companion matrix that sends
$(u_n,\ldots,u_{n+r-1})^{\mathsf T}$ to
$(u_{n+1},\ldots,u_{n+r})^{\mathsf T}$. Compute a splitting field
$K$ of its characteristic polynomial $t^r-\sum_{i=0}^{r-1}c_i t^i$:
factor over the current field and adjoin a root of a nonlinear
irreducible factor until the polynomial splits. Each extension
adds at least one distinct root.

Compute the Jordan form of $M$ over $K$. On a block $\lambda I+J$
of size $b$ with $\lambda\ne0$, its $n$th power is
\[
\sum_{t=0}^{b-1}\binom nt\lambda^{n-t}J^t.
\]
Consequently the contribution of a root $\lambda$ of multiplicity
$e$ to the first coordinate is $P_\lambda(n)\lambda^n$, with
$\deg P_\lambda<e$ when the contribution is nonzero. The blocks for
the zero eigenvalue vanish by index $s$, the multiplicity of the zero
root, with $s=0$ if that root is absent.

Let $D_0=[K:\mathbb Q]$. If $\beta\in K$ has order $m$ as a root of
unity, then $\varphi(m)=[\mathbb Q(\beta):\mathbb Q]\le D_0$. The formula
\[
\frac{\varphi(m)^2}{m}=\prod_{p^b\parallel m}p^{b-2}(p-1)^2\ge\frac12
\]
holds because all factors are at least one except possibly the factor
$1/2$ from $p^b=2$. Hence $m\le2D_0^2$. For each quotient of two nonzero
characteristic roots, test its first $2D_0^2$ positive powers in $K$.
The first power equal to one gives the order, if there is one.
Let $q$ be the least common multiple of these orders, or $1$ if
none is found.

After substituting $s+a+qn$ for $n$, the new base associated with
$\lambda$ is $\lambda^q$, with polynomial coefficient
$\lambda^{s+a}P_\lambda(s+a+qn)$. Combine equal bases and remove zero
polynomials. If two of the remaining bases had a root-of-unity
quotient, the original quotient would also have finite order, which
divides $q$ by construction. The new bases would therefore have been
equal.
\end{proof}

\subsection{Normalized minimal sums}\label{sec:12-normalized-minimal-sums}

Fix a residue class in \eqref{eq:sequence}. If the sum is empty, the
whole class consists of zeros. Otherwise let $\mathcal E_a$ be the
finite set of nonnegative integers at which at least one $P_i$ vanishes.
Factor the $P_i$ over $K$ and keep the roots of the linear factors
that are nonnegative integers. We test $\mathcal E_a$ separately
and consider $n\notin\mathcal E_a$ below, so that every summand is nonzero.

For $I\subseteq\{1,\ldots,k\}$ with $|I|\ge 2$, choose $j\in I$.
Put $d=|I|-1$ and let $T=\mathbb G_m^d$ be the torus with coordinates
indexed by $I\setminus\{j\}$. The ratios to the $j$th term give
the point $y_n\in T(K)$ with coordinates
\begin{equation}\label{eq:coordinates}
y_{n,i}=\frac{P_i(n)}{P_j(n)}
          \left(\frac{\alpha_i}{\alpha_j}\right)^n
\qquad (i\in I\setminus\{j\}).
\end{equation}
Let $H\subset T$ be given by $1+\sum_{i\in I\setminus\{j\}}y_i=0$.
Let $B\subset H$ be the closed union of the zero loci of all nonempty
proper subsums of the list consisting of $1$ and the $y_i$.

\begin{lemma}[Minimal-sum criterion]\label{lemma:1.2}
For $n\notin\mathcal E_a$, the subsum indexed by $I$ vanishes and has no
nonempty proper vanishing subsum if and only if $y_n\in H\setminus B$.
If the full sum is nonempty and $v_n=0$ at such an index, there is at
least one such $I$.
\end{lemma}

\begin{proof}
Division by the nonzero $j$th term preserves the vanishing of every
subsum. If the full sum vanishes, choose a nonempty vanishing subsum with
the fewest terms. It has at least two since all summands are nonzero.
\end{proof}

It is enough to bound the indices with $y_n\in H\setminus B$ for each
$I$. A zero of a proper subsum need not be a zero of $v_n$, so we will
evaluate the original recurrence at the resulting candidate indices.

\section{A height bound on each component}\label{sec:2-a-height-bound-on-each-component}

Fix the residue class and the choice of $I,j$. In this section $h$ denotes
absolute logarithmic Weil height, and $n$ lies outside $\mathcal E_a$.

\subsection{Log general type}\label{sec:21-log-general-type}

\begin{lemma}[Log-canonical bigness]\label{lemma:2.1}
Let $Y\subseteq H$ be a positive-dimensional geometrically irreducible
closed subvariety not contained in $B$, defined over a number field
containing the recurrence data. Its stabilizer in $T$ is finite. Write
$\overline Y$ for its closure in $P=(\mathbb P^1)^d$. One can compute a
projective birational morphism $\pi:X\to\overline Y$ from a smooth
projective variety, with an isomorphism over a dense open $U\subseteq Y$.
The reduced boundary
\begin{equation}\label{eq:boundary}
D=\bigl(\pi^{-1}(P\setminus T)\bigr)_{\mathrm{red}}
\end{equation}
is a divisor with geometric normal crossings, and the log-canonical
line bundle $L=\omega_X(D)$ is big.
\end{lemma}

\begin{proof}
If the stabilizer had positive dimension, its identity component over
the algebraic closure would be a positive-dimensional subtorus $G$.
For a geometric point $y\in Y\setminus B$, the translate $yG$ lies in
$Y\subset H$. Thus
\[
1+\sum_{i\in I\setminus\{j\}}y_i\chi_i(g)=0
\qquad(g\in G),
\]
where $\chi_i$ is the restriction of the $i$th coordinate character to
$G$. Include the constant term in the trivial character class. There
is at least one other class, since the coordinate characters separate
points of $G$. Independence of distinct characters forces the subsum
in each class to vanish. Each class is proper, contrary to $y\notin B$.

Resolve $\overline Y$, then principalize the ideal of the inverse image
of $P\setminus T$ on the smooth model~\cite[Theorems 2.4 and 2.5]{bravo}.
The resulting reduced inverse image is $D$ as in
\eqref{eq:boundary}. The embedded resolution is an isomorphism above
the smooth locus of $\overline Y$, and principalization is an
isomorphism away from the inverse image of the boundary. Thus we may
take $U$ to be the smooth locus of $Y$, computable by the Jacobian
criterion. Since $Y$ is closed in $T$, we have
$X\setminus D=\pi^{-1}(Y)$, a smooth variety mapping properly and
birationally to $Y$.

By Abramovich's theorem~\cite[Theorem 3]{abramovich}, the finite stabilizer
implies $\overline\kappa(Y)=\dim Y$. In Abramovich's definition, the
plurilogarithmic forms are regular at divisorial valuations centered
over $Y$~\cite[\S 2.1.4]{abramovich}. On this resolution their ring is
the section ring of $L$. In particular the exceptional divisors
over the interior of $Y$ do not enter $D$. Thus $L$ is big over the
algebraic closure, and hence over its field of definition by base change
of global sections.
\end{proof}

\subsection{Arithmetic estimates}\label{sec:22-arithmetic-estimates}

\begin{lemma}[Coordinate heights and boundary counting]\label{lemma:2.2}
For each fixed $i\in I\setminus\{j\}$ one can compute rational constants
$\delta>0$ and $c_1,c_2\ge 0$ such that
\begin{equation}\label{eq:coordinate-height}
h(y_{n,i})\ge \delta n-c_1\log(n+2)-c_2.
\end{equation}
For the model in Lemma~\ref{lemma:2.1}, enlarge $K$ to contain the model
data. If $y_n\in U(K)$, let $x_n$ be its unique lift. One can choose a
proper integral model and a finite set $S$ of places of $K$ such that,
after a common scaling of the $P_i$ to make their coefficients integral,
\begin{equation}\label{eq:boundary-count}
\begin{aligned}
N_S^{(1)}(D,x_n)
&\le \frac{1}{[K:\mathbb Q]}\sum_{i\in I}
         \log\left|\operatorname{Norm}_{K/\mathbb Q} P_i(n)\right|\\
&\le c_3\log(n+2)+c_4
\end{aligned}
\end{equation}
with computable rational $c_3,c_4\ge 0$. Here $N_S^{(1)}$ counts places
of contact with the boundary outside $S$, without multiplicity and
with weight $\log\operatorname{Norm}\mathfrak p/[K:\mathbb Q]$.
\end{lemma}

\begin{proof}
The height inequalities applied to \eqref{eq:coordinates} give
\[
h(y_{n,i})\ge n h(\alpha_i/\alpha_j)-h(P_i(n)/P_j(n)).
\]
The first height on the right is positive by Kronecker's theorem,
since $\alpha_i/\alpha_j$ is nonzero and not a root of unity.
The primitive integral minimal polynomial of $\alpha_i/\alpha_j$
gives its height from the leading coefficient and the absolute
values of its conjugates. Since these admit certified approximation,
one can compute a positive rational lower bound $\delta$. For the other term use
$h(P_i(n)/P_j(n))\le h(P_i(n))+h(P_j(n))$. If $P$ has degree $e$
and coefficients $a_0,\ldots,a_e$, the local triangle inequalities
give
\[
h(P(n))\le e\log(n+2)+h([1:a_0:\cdots:a_e])+\log(e+1).
\]
This gives \eqref{eq:coordinate-height}, independently of the component.

For the boundary estimate, multiply all $P_i$ by a common integer
to make their coefficients integral; the point $y_n$ is unchanged.
Take $S$ to contain the archimedean places and the finite places where
some $\alpha_i$ is not a unit. Enlarge $S$ to spread out the graph of
$\pi$ over the ring of $S$-integers, using an embedding
$X\hookrightarrow\mathbb P^M$. A proper model is obtained from the
graph in $\mathbb P^M\times(\mathbb P^1)^d$ by clearing the denominators
in its defining equations. If needed one can invert the finitely many
primes required for a monic Gr\"obner basis, giving a flat model.
For the boundary model take the inverse image of the union of the zero
and infinity sections in the projective-line factors. Its generic
support is $D$, and contact is tested in the original torus coordinates.

If $\mathfrak p\notin S$ divides none of the $P_i(n)$ with $i\in I$,
every coordinate of $y_n$ is a unit at $\mathfrak p$. Properness gives
a reduction of $x_n$, and that reduction misses the boundary. Each
possible contact is therefore charged to a prime dividing at least
one $P_i(n)$; counting such primes at most once gives the norm bound in
\eqref{eq:boundary-count}. Bounding $P_i(n)$ at each embedding
$K\hookrightarrow\mathbb C$ gives the logarithmic bound with
computable constants. In particular, if all $P_i$ are constant the
truncated count is bounded independently of $n$.
\end{proof}

\subsection{The cutoff on a component}\label{sec:23-the-cutoff-on-a-component}

\begin{lemma}[Effective height comparison]\label{lemma:2.3}
On the model of Lemma~\ref{lemma:2.1}, one can compute a very ample
line bundle $A$, an integer $m>0$, an effective divisor $E$, and
height presentations for $A$ and $L$ such that
\begin{equation}\label{eq:height-comparison}
m h_L(x)\ge h_A(x)-c_5
\qquad (x\notin\operatorname{Supp}E)
\end{equation}
for a computable rational $c_5\ge 0$. The choice of $h_A$ satisfies
$h_A(x_n)\ge h(y_{n,i})$ for every coordinate of $y_n$ whenever
$x_n$ is defined.
\end{lemma}

\begin{proof}
Take $A=H_X\otimes\pi^*\mathcal O_P(1,\ldots,1)$ for a very ample
bundle $H_X$. Use products of embedding coordinates for $H_X$ and the
pullbacks of the coordinate sections of $\mathcal O_P(1,\ldots,1)$.
This is the Segre presentation of a very ample bundle. Its height is
the sum of the embedding height on $X$ and the coordinate heights of
$\pi(x)$, so it dominates each coordinate height.

To make the height presentations effective, start with finite affine
trivializations of $L$ and $A$. For $L=\omega_X(D)$ these are obtained
by taking determinants of regular differentials on the smooth charts
and using local equations for $D$. A proposed section is a tuple of local
functions whose values agree under the transition maps. Agreement and
whether the tuple is nonzero are checked in the affine coordinate rings.

Enumerate $m\ge1$ together with candidate tuples representing a nonzero
global section of $L^{\otimes m}\otimes A^{-1}$. Bigness of $L$ gives
such a section for some $m$ by Kodaira's lemma. The joint enumeration
therefore terminates. Let $E$ be the zero divisor of the section found.

Twisting by a sufficiently high power of $H_X$ presents $L$ as the tensor quotient
of two globally generated bundles. To present $\mathcal O(E)$ choose
a power $M$ of $H_X$ for which $\mathcal O(E)\otimes M$ is globally
generated. These generating lists can be found by enumerating powers
and finite lists of sections together: on each affine chart the
list must generate the unit ideal, an ideal membership test.
Append to the generating list for $\mathcal O(E)\otimes M$ the
products of the defining section of $E$ and the generators of $M$.
Off $E$, this sublist has projective height $h_M$, so the full list
has height at least $h_M$. This presentation gives
$h_{\mathcal O(E)}\ge 0$ there.

The identity $\mathcal O(E)\simeq L^{\otimes m}\otimes A^{-1}$ compares
the presented heights up to a computable additive constant. Indeed,
after tensoring with a common globally generated twist, the comparisons
reduce to coefficient bounds in polynomial expressions for the lists
and homogeneous ideal identities showing that they generate, as in
\cite[Lemma 2.2]{vojta}. Such identities are found by ideal membership
and give numerical bounds by the local triangle inequalities.
This gives \eqref{eq:height-comparison} for the presentations used below.
\end{proof}

\begin{proposition}[Effective cutoff outside a proper closed subset]\label{proposition:2.4}
Under the hypotheses of Lemma~\ref{lemma:2.1}, one can compute a proper
closed subset $W\subsetneq Y$ and an integer $N_Y$ such that
$y_n\in Y\setminus W$ implies $n\le N_Y$.
\end{proposition}

\begin{proof}
Apply the effective truncated Vojta inequality~\cite[Theorem A]{vojta}
to $(X,D)$ with the model of Lemma~\ref{lemma:2.2} and the height
presentations of Lemma~\ref{lemma:2.3}. The auxiliary bundle $A$ is very
ample, hence big. Use degree bound one over $K$ and
$\epsilon=1/(2m)$. This computes a proper closed set $Z\subsetneq X$
containing $D$ and a constant. Adding a rational upper bound for the
logarithmic root discriminant of $K$ gives a computable $C$ such that
\[
h_L(x_n)\le N_S^{(1)}(D,x_n)+\frac{1}{2m}h_A(x_n)+C
\qquad(x_n\notin Z).
\]

For $x_n\notin Z\cup\operatorname{Supp}E$, \eqref{eq:height-comparison}
allows us to absorb the $h_A$ term into the left-hand side:
\[
\frac{1}{2m}h_A(x_n)
 \le N_S^{(1)}(D,x_n)+C+\frac{c_5}{m}
 \le c_3\log(n+2)+c_6,
\]
where $c_6=c_4+C+c_5/m$. The lower bound
\eqref{eq:coordinate-height} now gives
$\delta n\le b_1\log(n+2)+b_2$ for computable positive rationals
$b_1,b_2$. For $n\ge 2$, $\log(n+2)\le 2\sqrt{n+2}\le 3\sqrt n$,
so we can take
\begin{equation}\label{eq:cutoff}
N_Y=\left\lceil\max\left\{2,\left(\frac{6b_1}{\delta}\right)^2,
                           \frac{2b_2}{\delta}\right\}\right\rceil.
\end{equation}
If $n>N_Y$, both $3b_1\sqrt n$ and $b_2$ are strictly less than
$\delta n/2$, a contradiction.

Finally set
\[
W=(Y\setminus U)\cup\bigl(Y\cap\pi(Z\cup\operatorname{Supp}E)\bigr).
\]
The second set in this union is closed in $Y$ by properness and can be
computed by projective elimination. Both it and $Y\setminus U$ have
dimension less than $\dim Y$: for the second set use
$\dim X=\dim Y$ and that $Z$ and $\operatorname{Supp}E$ are proper
closed subsets of the irreducible variety $X$.
Every point of $Y\setminus W$ has a lift to which the bound applies.
\end{proof}

\section{Descent and termination}\label{sec:3-descent-and-termination}

\subsection{Descent on the exceptional locus}\label{sec:31-descent-on-the-exceptional-locus}

\begin{proposition}[Bound for a minimal vanishing sum]\label{proposition:3.1}
For a fixed normalized sum as in Section~\ref{sec:12-normalized-minimal-sums},
one can compute a bound $C(H)$ on the indices for which $y_n\in H\setminus B$.
\end{proposition}

\begin{proof}
Fix one $i\in I\setminus\{j\}$ for the lower bound
\eqref{eq:coordinate-height}. We compute a bound $C(Y)$ for the
indices with $y_n\in Y\setminus B$, by induction on dimension for
geometrically irreducible closed $Y\subseteq H$.

If $Y\subseteq B$, as tested by ideal membership in the coordinate
ring of the torus, return zero, since there are no such indices.
If $\dim Y=0$, compute an upper bound $h_0$ for the height of the
chosen coordinate on $Y$. For example, in the finite coordinate
algebra of $Y$, the characteristic polynomial of multiplication
by that coordinate vanishes at each of its possible values.
Its algebraic roots can be found exactly, and their heights
bounded above by a rational number. Thus a point $y_n$ of $Y$
satisfies
\[
\delta n\le c_1\log(n+2)+c_2+h_0.
\]
Taking positive rational majorants for the coefficients on the
right, \eqref{eq:cutoff} gives the desired bound.

For $\dim Y>0$ and $Y\not\subseteq B$, Proposition~\ref{proposition:2.4}
gives $N_Y$ and $W\subsetneq Y$. Compute the geometric irreducible
components $Y_1,\ldots,Y_t$ of $W$ not contained in $B$ by absolute
primary decomposition. This produces equations over finite
extensions of $K$, which we use as the coefficient fields on the
respective branches. The points $y_n$, already defined over $K$,
remain rational over these fields. Every $Y_j$ has smaller
dimension than $Y$, so its bound is computable by induction.
Set
\[
C(Y)=\max\{N_Y,C(Y_1),\ldots,C(Y_t)\}.
\]
If $y_n\in Y\setminus B$ and $n\le N_Y$, this bounds $n$.
If $n>N_Y$, then $y_n\in W\setminus B$ by the proposition. At least one
component containing $y_n$ is retained, since a component contained in
$B$ cannot contain $y_n$. Its bound applies. This also covers $t=0$:
there are then no points of $W\setminus B$. Every branch has strictly
decreasing dimension and each step has finitely many children.

Finally, $H$ is geometrically irreducible: eliminating one coordinate
identifies it with the open subset of $\mathbb A^{d-1}$ where the other
coordinates and $1$ plus their sum are all nonzero. For a two-term
sum this is a single point. Use $Y=H$ to obtain the required bound.
\end{proof}

\subsection{Reconstruction of the zero set}\label{sec:32-reconstruction-of-the-zero-set}

\begin{proof}[Proof of Theorem~\ref{theorem:1}]
Compute $s,q$ and the formulas of Proposition~\ref{proposition:1.1}.
Let $\mathcal R=\{0,\ldots,q-1\}$ and let $\mathcal A\subseteq\mathcal R$
consist of the classes whose sum in \eqref{eq:sequence} is empty.
For each $a\in\mathcal R\setminus\mathcal A$ and each subset $I$ of
at least two terms of its sum, compute the bound $C_{a,I}$ given
by Proposition~\ref{proposition:3.1}. Put
\[
N_a=\max\bigl(\{0\}\cup\{C_{a,I}: |I|\ge 2\}\bigr),
\qquad B_a=\mathcal E_a\cup\{0,\ldots,N_a\}.
\]
In particular $N_a=0$ if there are no such subsets. Define the finite
candidate set
\[
\mathcal C=\{m\in\mathbb N:m<s\}
\;\cup\!\bigcup_{a\in\mathcal R\setminus\mathcal A}
           \{s+a+qn:n\in B_a\}.
\]
Evaluate the original recurrence at the indices in $\mathcal C$
using exact rational arithmetic, and set $F=\{m\in\mathcal C:u_m=0\}$.
The progressions in the output are $s+a+q\mathbb N$ for $a\in\mathcal A$.

Every $m\in F$ is a zero by the evaluation test. If $m$ belongs to
one of the recorded progressions, its sum in \eqref{eq:sequence} is
empty, so $u_m=0$ as well.

Conversely, suppose $u_m=0$. If $m<s$, it was tested and included
in $F$. If $m\ge s$, division of $m-s$ by $q$ gives a unique expression
$m=s+a+qn$ with $a\in\mathcal R$ and $n\in\mathbb N$. For
$a\in\mathcal A$ this puts $m$ on a recorded progression. Otherwise
either $n\in\mathcal E_a$, or Lemma~\ref{lemma:1.2} gives a minimal
vanishing subsum indexed by some $I$. In the latter case
$n\le C_{a,I}\le N_a$. Thus $n\in B_a$ in both cases, and
$m\in F$ because the evaluation test succeeds at $m$.

This proves the claimed equality of zero sets. The procedure returns
yes precisely when $F\ne\varnothing$ or $\mathcal A\ne\varnothing$.
\end{proof}

\appendix
\section{Comparison with concurrent proofs}\label{app:comparison}

\subsection{Alp\"oge, Anonymous, and Claude}

On 7 December 2026, Alp\"oge and an anonymous collaborator released Lean
statements including an explicit bound for the Skolem problem~\cite{alpoge}.
Sutherland received the proof files on 12 December. His
\href{https://math.mit.edu/~drew/alpoge-anon-claude/project-03/logs/timeline.txt}{verification log}
records a successful comparison against \texttt{SkolemProblem.Statement}
at 00:23:09 UTC on 13 December. The
\href{https://math.mit.edu/~drew/alpoge-anon-claude/source/index.html}{source archives}
are now public. We do not know when the proof files were first made public.
The archive also contains their proof of
\href{https://math.mit.edu/~drew/alpoge-anon-claude/project-06/index.html\#VojtaConjectureProved}{a form of the truncated Vojta inequality with explicit bounds}.

Their Skolem proof and ours pass to nondegenerate residue classes
and examine minimal vanishing subsums. In the Alp\"oge development, a height bound for such
a subsum counts the finite places at which its terms do not all have the
same valuation, and includes an explicit discriminant term
(\href{https://math.mit.edu/~drew/alpoge-anon-claude/source/Arithmetic_part4of14.tar.gz}{\texttt{P.M41196}}, \texttt{w716406}).
After division by one term, this is the same boundary-contact test that
we use outside the fixed excluded places.
Their height bound uses a quantitative inequality for linear forms.
The exceptional subspaces furnished by that inequality are excluded:
membership in one forces a proper subsum to vanish
(\texttt{P.M42570}, \texttt{w239715}). The bound on a zero index then
compares the linear growth of the height of a power of a nontorsion root
quotient with the logarithmic growth of the heights of the polynomial
values (\texttt{P.M18667}, \texttt{w781877}).

Our proof also compares these two growth rates. Instead of excluding
special linear subspaces, we apply OpenAI's effective truncated Vojta
theorem~\cite[Theorem A]{vojta} on each resolved component, compute a
proper closed exceptional set, and descend on its components. The
Alp\"oge group's checked theorem gives an algorithm for the zero set
and explicit first-zero and eventual-periodicity bounds for integer
recurrences in terms of their order and input size
(\href{https://math.mit.edu/~drew/alpoge-anon-claude/project-03/index.html\#SkolemProblemProved}{\texttt{SkolemProblem.Statement}}).
Their integer-input result also applies to rational recurrences by
scaling $u_n$ to $CD^n u_n$ for suitable positive integers $C,D$.
Our cutoff is computed for each input without invoking their explicit
bounds.

\subsection{Goel's proof}

Goel posted an AI-assisted proof in prose on
\href{https://hexagonmath.org/2612.01979v1}{Hexagon Math}, establishing
decidability of the Skolem problem over every finitely generated
commutative ring~\cite[Theorem 2(c)]{goel}. In the
\href{https://hexagonmath.org/pdf/2612.01979v1\#page=32}{acknowledgments}
he credits most of the work to Anthropic's Claude, OpenAI's ChatGPT, and
Google's Gemini, working under his direction.

Goel dates the first version of his paper to 13 December 2026.
DataCite records registration of the
\href{https://api.datacite.org/dois/10.5281/zenodo.25179554}{DOI for version~1.04}
at 06:49:14 UTC on 14 December. Hexagon Math dates its posted version to
the same day.

Our argument and Goel's argument overlap over number fields: both
normalize a minimal vanishing sum, rule out positive-dimensional
stabilizers, and descend on the exceptional locus in Vojta's inequality.
Goel first proves a height bound on subvarieties of a torus hyperplane,
then applies it to polynomial-exponential equations in several
indices~\cite[Lemma 6.1, Proposition 6.2 and Theorem 6.3]{goel}.
We bound a single index directly on each component. Goel's extension
to rings of arbitrary characteristic uses Dong and Shafrir~\cite{dong}
in positive characteristic. His 33-page version~1.04 does not include
a Lean formalization; the Hexagon Math record lists one as planned
for version~2.

On 14 December, OpenAI Dot outlined our proof at 10:53 UTC.
The \href{https://github.com/alexlegeartis/MathNotSlop/commit/22fa5a61b8fe13587462737525cae390588e7a3a}{first commit containing our proof}
is timestamped 11:03:01 UTC. Both events followed Sutherland's verification
and the DOI registration for Goel's preprint. The earliest reference
to Goel's preprint we found in our correspondence with Dot is at 21:18
UTC that day. We do not know whether our Dot had encountered Goel's
preprint or the Lean sources of Alp\"oge, Anonymous, and Claude before
outlining our proof.

\section{Lean formalization}\label{app:lean}

In our Lean development~\cite{skolemlean} we prove the conclusion of Theorem~\ref{theorem:1}
for rational recurrences. It uses the same reduction to minimal sums
and the effective Vojta inequality, but it does not implement the
written algorithm verbatim. It searches for finite certificates
in place of several geometric constructions and proves both
that a valid certificate exists and that an accepted one gives
a correct bound.

\subsection{Checking the residue-class formulas}\label{sec:a1-checking-the-residue-class-formulas}

The formal counterpart of Proposition~\ref{proposition:1.1} checks a
proposed number field and exponential-polynomial formulas on the
residue classes. After removing the zero-root prefix, it compares
the first $r+\sum_i\ell_i$ terms on each class, where $r$ is the order
of the trimmed recurrence and $\ell_i$ is the length of the coefficient
list for $P_i$. The shifts of the difference span a space of dimension
at most $r+\sum_i\ell_i$. A later first disagreement would make the
shifts up to that index linearly independent, since they have distinct
first nonzero indices. This is the check proved correct by
\href{https://github.com/alexlegeartis/SkolemProblem/blob/6f6568d1200bfedeb68ecbe658503c4bf043b0d6/lean/SkolemCheckedPhaseCompiler.lean\#L50-L60}{\texttt{matchesPhase\_iff}}.

The checker also verifies nonzero bases and tests quotients for torsion
of order at most $2D_0^2$, where $D_0$ bounds the field degree.
Factoring and grouping show that an acceptable proposal exists, so
\href{https://github.com/alexlegeartis/SkolemProblem/blob/6f6568d1200bfedeb68ecbe658503c4bf043b0d6/lean/SkolemCheckedPhaseCompiler.lean\#L115-L123}{\texttt{compilePhases\_dom}}
proves termination of the search.

\subsection{The geometry of the height bound}\label{sec:a2-the-geometry-of-the-height-bound}

Our Lean proof uses the projective closure of $[1:y_1:\cdots:y_d]$ and a Segre
embedding that retains those coordinates. The resolution available in
the formalization of~\cite{vojta} supplies simple normal crossings
for the reduced inverse image of the coordinate boundary.

For bigness we use
\href{https://github.com/alexlegeartis/SkolemProblem/blob/6f6568d1200bfedeb68ecbe658503c4bf043b0d6/lean/SkolemModelRatios.lean\#L671-L705}{\texttt{fixedRank\_big\_of\_projective\_orbit}}.
It shows that the function field is algebraic over the field of ratios of
the minors of the logarithmic differentials, without invoking Abramovich's
theorem. The resulting polynomial
relations bound the orbit coordinate heights in terms of the
log-canonical height, as checked by
\href{https://github.com/alexlegeartis/SkolemProblem/blob/6f6568d1200bfedeb68ecbe658503c4bf043b0d6/lean/SkolemModelHeight.lean\#L373}{\texttt{orbit\_height\_le\_logSelf}}.
Consequently the formal proof uses the log-canonical bundle $L$ both
as the log-canonical term and as the auxiliary big bundle in Theorem A,
with degree bound one and $\epsilon=1/2$. There is no separate ample
height or search for a section of $L^{\otimes m}\otimes A^{-1}$.

\subsection{A finite certificate for descent}\label{sec:a3-a-finite-certificate-for-descent}

Rather than decomposing exceptional loci into irreducible components,
our Lean proof uses polynomial ideals. At a prime ideal, the
certificate specifies the model, lift, boundary and height data over
one field. The checker replays the Vojta solver for the recorded
number of steps. On an open set where the lift denominator $g$ is
nonzero, pull back an equation of the exceptional set and clear denominators
to obtain a polynomial $p$. Every sufficiently late point satisfies
$gp=0$: either $g=0$ or the lift lies in the exceptional set.
The certificate checks nonmembership of $gp$ in the original prime
ideal, so adjoining it strictly enlarges that ideal.

At a proper nonprime ideal $\mathfrak a$, take $a,b\notin\mathfrak a$
with $ab\in\mathfrak a$. The zero loci of $\mathfrak a+(a)$ and
$\mathfrak a+(b)$ cover the zero locus of $\mathfrak a$, and both
ideals are strictly larger. Noetherian induction gives a finite tree.
\href{https://github.com/alexlegeartis/SkolemProblem/blob/6f6568d1200bfedeb68ecbe658503c4bf043b0d6/lean/SkolemDescentSearch.lean\#L112-L132}{\texttt{findBound\_dom} and \texttt{findBound\_sound}}
establish termination and soundness for the corresponding certificate
search. The concrete checker meets the local hypotheses of both lemmas
by
\href{https://github.com/alexlegeartis/SkolemProblem/blob/6f6568d1200bfedeb68ecbe658503c4bf043b0d6/lean/SkolemConcreteResolves.lean\#L17-L23}{\texttt{concrete\_resolvesBlocks}}.
The search does not execute a resolution or a geometric irreducible
decomposition.

\subsection{The zero-set and decision theorems}\label{sec:a4-the-zero-set-and-decision-theorems}

The last step of Section~\ref{sec:32-reconstruction-of-the-zero-set}
corresponds to
\href{https://github.com/alexlegeartis/SkolemProblem/blob/6f6568d1200bfedeb68ecbe658503c4bf043b0d6/lean/SkolemRawZeroOutput.lean\#L29-L60}{\texttt{rawReport\_spec}}.
The Lean algorithm uses one common cutoff for all residue classes,
tests the prefix and the indices below that cutoff, and starts its
progressions at the cutoff rather than at local index zero.
The period is the length of a nonempty list of class indicators, as
proved in
\href{https://github.com/alexlegeartis/SkolemProblem/blob/6f6568d1200bfedeb68ecbe658503c4bf043b0d6/lean/SkolemRationalFinalWire.lean\#L71-L97}{\texttt{trimReportPlan\_spec}},
so the recorded steps are positive. The correctness proof uses
division with remainder to show both directions of membership in
the finite list and progressions.

In the \href{https://github.com/alexlegeartis/SkolemProblem/blob/6f6568d1200bfedeb68ecbe658503c4bf043b0d6/lean/SkolemConcreteZeroSet.lean\#L20-L43}{final Lean module},
\texttt{computable\_computeZeroSet} proves computability from the finite
input alone, and \texttt{computeZeroSet\_correct} proves exact membership
in the output at every original index. Likewise
\texttt{computable\_decideSkolem} and \texttt{decideSkolem\_correct}
prove computability and correctness of the yes/no decision.
The signatures require no supplied period, cutoff or certificate. Lean
reports only \texttt{propext}, \texttt{Classical.choice}, and
\texttt{Quot.sound} as axioms for the four declarations.
The repository gives a
\href{https://github.com/alexlegeartis/SkolemProblem/blob/main/lean/CROSSWALK.md}{step-by-step cross-reference}
and
\href{https://github.com/alexlegeartis/SkolemProblem/blob/main/lean/README.md}{replay instructions}.

\section*{Acknowledgments}

OpenAI Dot helped develop the reduction to the effective truncated
Vojta theorem, write and revise this note, and formalize the argument
in Lean.

\end{document}